\documentclass[11pt]{amsart}
\usepackage[margin=1in]{geometry}
\usepackage{hyperref}

\newtheorem{theorem}{Theorem}
\newtheorem{proposition}[theorem]{Proposition}
\newtheorem{lemma}[theorem]{Lemma}

\theoremstyle{remark}
\newtheorem{remark}[theorem]{Remark}

\newcommand{\R}{\mathbb R}
\newcommand{\Z}{\mathbb Z}
\newcommand{\avg}[2]{\left\langle #1\right\rangle_{#2}}
\DeclareMathOperator{\diver}{div}
\DeclareMathOperator{\Var}{Var}

\title{When does turbulence strictly help a feeble fish?}
\author{D.~Burago}
\date{November 2026 --- revised working draft}
\begin{document}

\begin{abstract}
This paper is based on ideas by A. Novikov, S. Ivanov, and the author. 
The main point is a strict inequality. 
A fish can swim at speed at most one relative to an incompressible current.
We ask whether it can reach every distant target in less time than it would
take in still water. For steady, bounded, globally Lipschitz currents with
vanishing mean drift on large cubes, we characterize uniform strict
enhancement. It holds exactly when the mean absolute value of every
directional component is bounded away from zero on cubes of some fixed
size. The current may be aperiodic. In periodic media the corresponding
threshold is the reciprocal of the radius of the largest origin-centered
ball in the limiting reachable shape. For the translating cellular
currents studied here, strict enhancement fails exactly at unit
translation speed.
\end{abstract}
\maketitle

\section{The problem and the main result}

We continue the study of reachability in incompressible currents begun in
\cite{BIN17,BIN20}.
In still water a fish that swims at speed at most one can reach a point at
distance $d$ in time $d$. Now place it in a current $V(x,t)$ that may be faster
than the fish. Its paths are the absolutely continuous solutions of
\[
 \dot\gamma(t)=V(\gamma(t),t)+u(t),\qquad |u(t)|\leq 1
 \quad\text{for a.e. }t.
\]
The fish chooses the measurable control $u$. The unit ball is a constraint on
its velocity relative to the water.

Suppose $V$ is bounded, locally Lipschitz, and divergence-free in space, and
that its spatial averages over large cubes tend uniformly to zero, including
uniformly in time. Following their work on steady currents \cite{BIN17},
Burago, Ivanov and Novikov \cite[Theorem~1.2]{BIN20} proved that
for each $a>1$ there is a $C$ such that the fish can reach $x$ from $x_0$ at
\emph{any prescribed} time $t\geq t_0+a|x-x_0|+C$. Problem~20(1) of
\cite{BCLQ} asks when one can take $a<1$. We call this \emph{strict
enhancement}. The requirement concerns every starting point and target,
including targets in directions that are least helped by the flow.

Write $\avg{f}{Q}=|Q|^{-1}\int_Q f$. The smallness of $\avg{V}{Q}$ can come
from cancellation even when $V$ is large. Our other hypothesis ensures that
there is something to cancel in every direction.

\begin{theorem}[Steady currents]\label{thm:main}
Fix $N\geq2$ and positive constants $M,\Lambda,L_0,c$. Let $\delta(\ell)$ be
a nonnegative function tending to zero as $\ell\to\infty$. Consider steady
fields $V$ on $\R^N$ with $|V|\leq M$, $\operatorname{Lip}V\leq\Lambda$,
and $\diver V=0$, satisfying
\begin{align}
 |\avg{V}{Q}|&\leq\delta(\ell)
       &&(Q\text{ of side }\ell),\label{eq:drift}\\
 \avg{|V\cdot n|}{Q}&\geq c
       &&(Q\text{ of side }L_0,\ |n|=1).
       \label{eq:nd}
\end{align}
The bounds are required for all such cubes and directions.
There exist $a<1$ and $C<\infty$, depending only on these data, such that
every $x$ is reachable from every $x_0$ at each time $t\geq a|x-x_0|+C$.

Conversely, for a fixed steady, bounded, globally Lipschitz,
divergence-free current satisfying \eqref{eq:drift}, if such $a$ and $C$
exist, then \eqref{eq:nd} holds for some $L_0,c>0$.
\end{theorem}

Here the cubes may have any orientation. We call \eqref{eq:nd} uniform
non-degeneracy. It excludes, for example, a steady shear with all velocities
parallel to one line. A time-dependent cellular flow can satisfy
\eqref{eq:nd} at every instant and still have a moving barrier that prevents
enhancement.

Sections~\ref{sec:per}--\ref{sec:cells} develop the periodic picture and give
this example. The proof of Theorem~\ref{thm:main} is in Section~\ref{sec:steady}.
Its starting point is an obstruction: if the fish cannot beat unit speed
from a given point in a given direction, then its possible gain defines a
function growing at most at rate one along every admissible path. Far
downstream, on a suitable cube, this function is close to the coordinate in
the direction of travel. We test it against a divergence-free flux that puts
more weight where the water moves favorably.

\section{Periodic currents and the limiting reachable shape}\label{sec:per}

Assume that the current is Lipschitz, periodic in space and time,
divergence-free in space, and has zero spatial mean at each time.
We use the periodic results of \cite{CNS} on the spatial period torus
and the time circle of the given period, with normalized averages.
The control representation identifies
the set reachable from $K_0$ at time $t$ with the evolved set $\{U(\cdot,t)\geq
0\}$ in the inviscid $G$-equation
\[
 U_t=|D U|-V\cdot D U,\qquad K_0=\{U(\cdot,0)\geq0\}.
\]
The sign here corresponds to the forward path velocity $V+u$. In the
notation of Cardaliaguet, Nolen and Souganidis \cite{CNS}, we use the
coefficient $-V$. Write $\bar H$ for the effective Hamiltonian. It is
convex, positively homogeneous of degree one, and satisfies
$\bar H(P)\geq |P|$. The limiting reachable shape is
\[
 W=\{y\in\R^N:\ P\cdot y+\bar H(P)\geq0\text{ for every }P\in\R^N\}.
\]
In particular, the support value of $W$ in the unit direction $n$ is
$\bar H(-n)$. The radius of the largest origin-centered ball in $W$ is
$r=\min_{|P|=1}\bar H(P)$.

\begin{proposition}\label{prop:astar}
The infimum $a_*$ of the coefficients in the reachability bound is $1/r$.
In particular, strict enhancement holds if and only if
$\bar H(P)>|P|$ for all $P\neq0$.
\end{proposition}

\begin{proof}
For a fixed compact initial set, the outer bound in \cite[Theorem~1.5]{CNS}
is $(t+C)W$ for all sufficiently large $t$. Apply it to the starting point
$0$. Choose a unit $n$ for which $\bar H(-n)=r$. Reaching $dn$ by the
prescribed time $ad+C'$ for arbitrarily large $d$ requires $1\leq ar$.

For the other bound, choose a fixed cube $K$ large enough for the inner
bound in \cite[Theorem~1.5]{CNS}. Move it by a period-lattice vector $k$ so
that $x_0-k$ is in a fixed fundamental domain. By \cite[Theorem~1.2]{BIN20},
at a time $t_1$ that is an integer multiple of the time period and lies a
uniformly bounded time after $t_0$, the fish can reach every point of
$k+K$. After an additional time $T$ it can therefore reach every point of
$k+(T-C T^{2/3})W$ for all sufficiently large $T$. This set contains a ball
of radius $r(T-C T^{2/3})$ centered at $k$. For each $a>1/r$, increasing the
additive constant absorbs both the sublinear error and the bounded
displacements and delays. Thus the required bound holds for all such $a$.
\end{proof}

For a steady mean-zero periodic flow, \cite[Theorem~1.3]{CNS} gives a simple
test:
\[
 \bar H(P)=|P|\quad\Longleftrightarrow\quad V(x)\cdot P=0
 \quad\text{for every }x.
\]
In the plane this says that strict enhancement holds precisely when the
flow is not a shear (including the zero flow among shears).

\begin{proposition}[Uniform estimate for steady periodic currents]
\label{prop:steady-periodic}
Fix the dimension and the period $L$. Among steady, $L$-periodic,
divergence-free currents with mean zero, $|V|\leq M$,
$\operatorname{Lip}V\leq\Lambda$, and $\avg{|V\cdot n|}{\rm cell}\geq c>0$ for
every unit $n$, there is a uniform $\kappa>0$ such that
$a_*\leq(1+\kappa)^{-1}$.
\end{proposition}

\begin{proof}
For each $V$ in the class, the strict inequality in the periodic criterion
and the inner bound in Proposition~\ref{prop:astar} give a time $T_V>0$
and a gain $\kappa_V>0$. From every initial point one can then advance by
at least $(1+\kappa_V)T_V$ in each prescribed direction in time $T_V$.
When the same control is used in a nearby flow $V'$, the endpoint changes
by at most $T_V e^{\Lambda T_V}\|V'-V\|_\infty$, by Gronwall's inequality.
Thus the advance persists with gain $\kappa_V/2$ throughout a
neighborhood of $V$. The class is compact in the uniform norm on the
period cell. A finite cover gives a common lower bound $\kappa>0$ on the
gains. For each $V'$ and direction, repeat its advance with the same
duration from the new starting point. The outer bound for the limiting
shape now implies $\bar H_{V'}(-n)\geq 1+\kappa$ in every unit direction $n$.
\end{proof}

\section{Barriers moving at unit speed}\label{sec:bar}

\begin{lemma}[A moving hyperplane]\label{lem:barrier}
Let $e$ be a unit vector. Suppose $V(x,t)\cdot e=0$ whenever
$x\cdot e=b-t$. A fish starting on the side $x\cdot e\geq b-t$ stays on
that side of the moving hyperplane.
\end{lemma}

\begin{proof}
Let $f(t)=\gamma(t)\cdot e-b+t$ be the signed distance to the hyperplane.
On a compact time interval, the local Lipschitz bound gives
$V(\gamma(t),t)\cdot e\geq -K|f(t)|$. Since $u\cdot e\geq-1$,
we have $f'\geq -K|f|$. On an interval where $f<0$ this reads
$f'\geq Kf$, so $e^{-Kt}f(t)$ cannot decrease from zero.
\end{proof}

If such hyperplanes occur for every $b\in\Z$, use the nearest plane behind
the initial point, at distance at most one. At elapsed time $T$ the fish
has advanced by at most $T+1$ in direction $-e$. In particular strict
enhancement is impossible.

\begin{proposition}[A bounded correction to the moving coordinate]
\label{prop:barrier}
For a bounded, locally Lipschitz flow and a unit $e$, the following are
equivalent.
\begin{enumerate}
\item For every admissible path starting at any $(x,t)$, its advance in
direction $-e$ after time $T$ is at most $T+C$ with a uniform $C$.
\item There is a bounded function $z(x,t)$ such that $x\cdot e+t+z(x,t)$
is nondecreasing along every admissible path.
\end{enumerate}
\end{proposition}

\begin{proof}
The second statement bounds the advance by $T+2\|z\|_\infty$.
For the converse set
\[
 g(x,t)=\sup_{\gamma,T\geq0}[-\gamma(t+T)\cdot e-T],
\]
where the paths start at $(x,t)$. The first statement gives
$-x\cdot e\leq g(x,t)\leq -x\cdot e+C$. Appending a path to a segment
of length $h$ gives
$g(x,t)\geq g(\gamma(t+h),t+h)-h$. Hence $-g(x,t)+t$ is nondecreasing
along paths and has the required form.
\end{proof}

\section{A moving cellular pattern}\label{sec:cells}

Cardaliaguet, Nolen and Souganidis exhibited a translating product
stream function at unit speed for which equality holds in one
direction \cite[discussion after Theorem~1.4]{CNS}. We classify the
speeds and equality directions for the following cellular family.

Take smooth $1$-periodic functions $E_1,E_2$ vanishing at the integers
and define, for a real speed parameter $\sigma$,
\[
 E(x,t)=E_1(x_1+\sigma t)E_2(x_2),\qquad
 V^\sigma=(\partial_2 E,-\partial_1 E).
\]
Assume that in each grid cell the regular interior streamlines are
nested simple closed curves and their union has full measure in the cell.
For example, take $E_1(s)=E_2(s)=\sin(2\pi s)$ and use the half-integer grid in both
coordinates. More generally, one can use the finer product grid whenever
the profiles have additional cell boundaries. The curves here are
streamlines of the spatial field with $t$ held fixed. The actual current
is time-dependent for $\sigma\neq0$.

\begin{theorem}\label{thm:cells}
For this family, strict enhancement holds exactly when $|\sigma|\neq1$.
For $\sigma=1$ the only unit $P$ with $\bar H(P)=1$ is $e_1$.
For $\sigma=-1$ it is $-e_1$.
\end{theorem}

\begin{proof}
For a steady pattern ($\sigma=0$) the steady periodic criterion applies:
a field with these closed streamlines cannot lie in a fixed line. For
$\sigma\neq0$, take the time period $\mathcal P=1/|\sigma|$. For the
necessity part of \cite[Theorem~1.4]{CNS}, take the discounted corrector
and its mollifications on $\mathbb T^2\times(\mathbb R/\mathcal P\mathbb Z)$.
The proof uses the normalized average over this torus, spatial averages
on the period cell and on transverse subtori, and cancellation of the
time derivative over a full period. These steps give the same equality
condition with time period $\mathcal P$.

Suppose $\bar H(P)=|P|$ and put $p=P/|P|$. The criterion provides a
bounded corrector of the form $\widehat z(p\cdot x+t)$, with
$\widehat z'\geq-|P|$ in distributions. For each fixed time, set
$f(s)=\widehat z(s)+|P|s$. The divergence condition in the equality
criterion gives invariance of $f(p\cdot x+t)$ under the flow of the
frozen spatial field, in the almost-everywhere sense of
\cite[Lemma~3.2]{CNS}.

Near a regular closed streamline, use the stream function as a
transverse coordinate and an angular coordinate along the nearby
streamlines. In these coordinates the divergence condition says that
the distributional derivative of $f(p\cdot x+t)$ along the angular
coordinate vanishes. Indeed, area preservation makes the product of
the area density and the angular velocity constant along each circle,
and that product is nonzero. By Fubini, $f(p\cdot x+t)$ is constant
for arclength almost every point on almost every streamline in the
annulus. A countable cover by such annuli gives this conclusion on
streamlines whose union has full measure in the cell.

The projection $x\mapsto p\cdot x+t$ maps arclength-null subsets of
each streamline to Lebesgue-null sets. Thus $f$ is constant almost
everywhere on the projection interval of each of these streamlines.
The intervals are nested because the extrema of a linear coordinate
over the region enclosed by a curve occur on its boundary. The
interiors of these intervals exhaust the open projection of the cell,
since the streamlines used here are dense in the cell. The constants
agree on overlapping interiors. Thus $f$ is constant almost everywhere
on the open projected interval of each cell.

A fixed cell of the pattern moves with velocity $-\sigma e_1$. Its
interval in the $s$ coordinate moves with velocity $1-\sigma p_1$. If
this is nonzero, the intervals of the same cell at nearby times overlap
and together sweep the real line. A countable chain of overlapping
intervals suffices. This would make $f$ constant almost everywhere on
$\mathbb R$, incompatible with bounded $\widehat z$.

It remains to consider $\sigma p_1=1$. If $p_2\ne0$, the projected intervals
of horizontally adjacent cells overlap, because the vertical side
contributes a nonzero length to both projections. Following any one row
covers the real line since $p_1\ne0$. Again $f$ would be constant. Therefore
$p=\operatorname{sgn}(\sigma)e_1$ and $|\sigma|=1$.

Conversely, when $|\sigma|=1$, Lemma~\ref{lem:barrier} applies with
$e=\operatorname{sgn}(\sigma)e_1$ and integer offsets. The support value of
$W$ in direction $-e$ is at most one by the inner shape bound, and it is at
least one since $\bar H(e)\geq1$. Thus $\bar H(e)=1$.
\end{proof}

This family gives a time-dependent counterexample to a version of
Theorem~\ref{thm:main} without steadiness. At every time the spatial mean
is zero and each directional component has positive mean absolute value
on a period cell. The latter follows from the closed streamlines and is
uniform in direction by compactness of the unit circle. Translations of
the spatial pattern preserve these averages on axis-parallel period cells.
An arbitrarily oriented cube of a fixed sufficiently large side contains
such a cell, giving a uniform positive lower bound in \eqref{eq:nd}.

\begin{remark}
For $|\sigma|>1$, and for a large-amplitude profile with a nondegenerate
extremum, one can see enhancement directly in the pattern's direction
of motion. In coordinates $y=x+\sigma t e_1$, the stream function gains
the term $\sigma y_2$. After factoring out the large amplitude, this
term is a small perturbation near the extremum. A passive trajectory
on a small closed orbit there stays at bounded distance from the
translating pattern, so its laboratory displacement is
$-\sigma t e_1+O(1)$.
\end{remark}

\section{Proof of the steady-current theorem}\label{sec:steady}

\subsection{Necessity of the directional lower bound}
Suppose that the uniform travel-time bound holds with $a<1$ and $C$,
but that \eqref{eq:nd} fails for every choice of $L_0,c>0$. For each
integer $j\geq1$ choose a cube $Q_j$ of side $j$, centered at $x_j$,
and a unit vector $n_j$ with
\[
 \int_{Q_j}|V\cdot n_j|<j^{-1}.
\]
After passing to a subsequence, the fields $V_j=V(x_j+\cdot)$ converge
locally uniformly to a field $W$, and $n_j\to n$. Every fixed ball
about the origin lies in $Q_j-x_j$ for all large $j$, regardless of
the orientation of $Q_j$. The integral bound therefore gives
$W\cdot n=0$ everywhere.

We may increase $a$ and $C$ so that $0<a<1$ and $C\geq0$. Fix $d$ so
large that $T=ad+C<d$. In each $V_j$ there is a control reaching $dn$
from the origin at time $T$. Use those same controls in $W$. The
two paths for each control stay in the ball of radius $(M+1)T$, and
Gronwall's inequality shows that their endpoints differ by $o(1)$
as $j\to\infty$, uniformly in the controls. In $W$ the velocity in
direction $n$ is at most one, so the $n$-coordinate of every endpoint
at time $T$ is at most $T$. This contradicts $T<d$.

\subsection{From one local advance to a uniform travel-time bound}
Let $\mathcal F$ be the class in Theorem~\ref{thm:main}. Say that $(V,x_0,n)$
is \emph{pinned} if every fish path from $x_0$ satisfies
\[
 n\cdot(\gamma(T)-x_0)\leq T\qquad (T\geq0).
\]
We first show that it is enough to rule out pinned triples.

By translation invariance we may take $x_0=0$ in the compactness argument.
The class $\mathcal F$ is compact for local uniform convergence:
Arzel\`a--Ascoli gives subsequential convergence on compact sets, and
each defining bound passes to the limit. If $(V,0,n)$ is unpinned, some
control gives a strictly better advance at a fixed time $T>0$.
The same control works with a slightly smaller gain for nearby fields
and directions. Indeed, the path stays in the ball of radius $(M+1)T$,
where local uniform convergence and Gronwall's inequality control the
endpoint. Varying $n$ changes the projection of the displacement
continuously. If there are no pinned triples, a finite cover of
$\mathcal F\times S^{N-1}$ gives a common gain $\kappa>0$ and a finite
collection of positive durations bounded above by $T_{\max}$. From any
starting point and in any prescribed direction there is a block of
one of these durations $T$ with advance at least $(1+\kappa)T$.

To use these blocks, aim each one at the target from the current position.
At distance $d$, write $q$ for the displacement in a block and $n$ for
the direction to the target. Then
\[
 |dn-q|\leq d-n\cdot q+\frac{|q|^2}{2d},\qquad |q|\leq(M+1)T .
\]
Choose $R$ so large that the error is at most $\kappa T/2$ whenever $d>R$
and $T\leq T_{\max}$. Until the fish enters the ball of radius $R$ about the
target, each block shortens the distance by at least $(1+\kappa/2)T$.
The durations have a positive minimum, so the procedure terminates.
Summing gives arrival in this ball by time $|x-x_0|/(1+\kappa/2)$.

Finally, \cite[Theorem~1.2 and the following remark]{BIN20} with $a=2$
gives a uniform $C_{\rm bin}$ for the class, since the bound on $V$ and the
rate of convergence in \eqref{eq:drift} are common. From within distance
$R$ the fish can therefore reach the target at any prescribed remaining
time at least $2R+C_{\rm bin}$. This proves the desired travel-time bound
once pinning is excluded.

\subsection{A function that records the largest possible gain}
Assume $(V,x_0,n)$ is pinned. Write $s(x)=n\cdot(x-x_0)$ and $v=V\cdot n$.
At each point $x$, define the excess
\[
 b(x)=\sup_{\gamma,T\geq0}\big(s(\gamma(T))-s(x)-T\big),
\]
where the paths start at $x$. This supremum is nonnegative by taking $T=0$.
It is lower semicontinuous because the endpoint for a fixed control and
duration varies continuously with the initial point. If the fish can get
from $x_0$ to $x$ in time $t_x$, pinning applied to a path through $x$ gives
$b(x)\leq t_x-s(x)$. In particular, for every $\eta>0$, the reachability bound
of \cite{BIN20} gives
\begin{equation}\label{eq:excess}
 0\leq b(x)\leq |x-x_0|-s(x)+\eta|x-x_0|+C_\eta .
\end{equation}
Thus $b$ is locally bounded.

For any prescribed $\varepsilon\in(0,1)$ and every sufficiently large
$\rho$, there is a cube $B$ of side $\rho$, with one axis parallel to $n$,
on a neighborhood of which $b\leq\varepsilon\rho$.
To see this, center the cube at $x_0+Dn$, where $D=K_N\rho/\varepsilon$
and $K_N$ is sufficiently large. On the concentric cube of side $2\rho$,
write $x-x_0=s(x)n+z$ with $z\perp n$. There $s(x)\geq D/2$,
$|x-x_0|\leq 2D$, and
\[
 |x-x_0|-s(x)=\frac{|z|^2}{|x-x_0|+s(x)}
             \leq \frac{N\rho^2}{D}\leq \frac{\varepsilon\rho}{3}.
\]
Choose $\eta>0$ so that $2\eta D\leq\varepsilon\rho/3$, which is possible
independently of $\rho$. Then take $\rho$ large enough that
$C_\eta\leq\varepsilon\rho/3$. The side length can in particular be
chosen to be a multiple of any fixed length.

\subsection{A bound on the progress of divergence-free fluxes}
Set $w=s+b$. Concatenating a segment of length $h$ with paths starting
at its endpoint gives
\[
 w(\gamma(h))\leq w(\gamma(0))+h .
\]
We use this inequality to test a whole family of controlled motions at
once. A bounded vector field $Y$ will represent their flux: if
$Y=\zeta(V+u)$, the density is $\zeta$ and the velocity relative to the
water is $u$. If $\diver Y=0$, the flux has no interior sources or sinks.

\begin{lemma}\label{lem:weak}
Suppose $0\leq b\leq E$ on a neighborhood of a cube $B$. Let
$\zeta\geq0$ be bounded and let $u$ be measurable with $|u|\leq1$ a.e.
If $Y=\zeta(V+u)$ satisfies $\diver Y=0$ in $B$ in distributions, then
\[
 \int_B (Y\cdot n-\zeta)\,dx
 \leq E\|Y\|_{L^\infty(B)}\,|\partial B|,
\]
where $|\partial B|$ is the surface area.
\end{lemma}

\begin{proof}
For every constant control $q$ with $|q|\leq1$, the flow of $V+q$
preserves volume. Multiply $w(\gamma(h))\leq w(\gamma(0))+h$
by a nonnegative test function of the starting point, integrate,
and change variables by this flow. Dividing by $h$ and letting $h$
decrease to zero gives
\[
 (V+q)\cdot Dw\leq dx
\]
in distributions. In particular, $\mu=dx-V\cdot Dw$ is a nonnegative
Radon measure. With $q$ equal to each signed coordinate vector,
$-\mu\leq D_iw\leq\mu$. Hence $w$ has locally bounded variation, meaning
that its distributional derivatives are locally finite measures.

Let $w_h=w*\theta_h$ be a mollification with a symmetric nonnegative
kernel supported in the radius-$h$ ball. Convolving the inequalities
for constant $q$ and taking their supremum gives
\[
 V\cdot\nabla w_h+|\nabla w_h|\leq 1+|c_h|,
 \qquad c_h=(V\cdot Dw)*\theta_h - V\cdot\nabla w_h .
\]
The convolution formula writes $c_h(x)$ as the integral of
$\theta_h(x-y)(V(y)-V(x))$ against $Dw(y)$. Its $L^1(B)$ norm is at most
$\Lambda h\,|Dw|(B+B_h(0))$, which tends to zero. Symmetry keeps the
affine part unchanged, so $w_h=s+b_h$ with $0\leq b_h\leq E$ on $B$
for small $h$.

It follows that
$Y\cdot n+Y\cdot\nabla b_h=Y\cdot\nabla w_h\leq\zeta(1+|c_h|)$.
Integrate against cutoffs $\chi$ that vanish near $\partial B$ and
tend to one in the interior. Since $\diver Y=0$,
\[
 -\int_B\chi\,Y\cdot\nabla b_h=\int_B b_hY\cdot\nabla\chi .
\]
Take the cutoffs to increase linearly across a thin inner strip, so that
$\int_B|\nabla\chi|\to|\partial B|$. This bounds the right-hand side
by $E\|Y\|_\infty|\partial B|$ in the limit. Let $h\to0$ to obtain the
claim.
\end{proof}

\subsection{Cross-sectional variation}
We next construct a flux that violates Lemma~\ref{lem:weak} on a
sufficiently large cube. The first observation is that $v$ must vary
across sections perpendicular to $n$. Its mean absolute value is
bounded below by \eqref{eq:nd}, yet the mean on a sufficiently broad
section is small by incompressibility and \eqref{eq:drift}.

Let $C$ be a transverse cube of side $L$ and write $S_s=C\times\{s\}$,
using the coordinate $s$ along $n$. Put $m(s)=\avg{v}{S_s}$.
The divergence theorem on the column between two sections bounds the
change in their normal flux by the flux across the sides. After division
by the section area,
\begin{equation}\label{eq:slice-lip}
 |m(s)-m(t)|\leq \frac{2(N-1)M}{L}|s-t|.
\end{equation}
Choose $d$, an integer multiple of $L_0$, so large that
$\delta(d)\leq\min(c/8,1/8)$. Choose $L$ to be an integer multiple of $d$
with $2(N-1)Md/L\leq\min(c/8,1/8)$. Every slab $S=C\times[s,s+d]$
tiles by $d$-cubes, so $|\avg{v}{S}|\leq\delta(d)$. By
\eqref{eq:slice-lip}, throughout the slab,
\[
 |m|\leq\min(c/4,1/4).
\]
The same slab tiles by $L_0$-cubes, so $\avg{|v|}{S}\geq c$.
Consequently $\avg{|v-m|}{S}\geq 3c/4$, and Cauchy--Schwarz yields
\begin{equation}\label{eq:var}
 \avg{(v-m)^2}{S}\geq g,\qquad g=(3c/4)^2.
\end{equation}
The bound holds for every such slab and every transverse column.
In particular it holds on average over a cube $B$ with side length a
multiple of $L$, partitioned into these columns and slabs.

\subsection{A controlled flux that favors faster water}
In each column let $A=|S_s|=L^{N-1}$, $F(s)=\int_{S_s}v$, and
$Q(s)=\int_{S_s}v^2$. We perturb the unit control $n$ and give more weight
to points where $v$ is large. The shifted weight
\[
 \alpha(s)=\frac{F(s)+Q(s)}{A+F(s)},\qquad
 \phi(x)=v(x)-\alpha(s(x))
\]
has been chosen so that $\int_{S_s}\phi(1+v)=0$. The denominator is at
least $3A/4$ by the bound on $m$. Both $\phi$ and its derivative in the
$n$ direction are uniformly bounded. Fix positive numbers $\Theta$
and $\beta$, to be chosen below, and put
\[
 r(x)=\phi(x)(1+v(x))-\beta\Theta .
\]
The section integral of $r$ is $-\beta\Theta A$, independent of $s$.
Hence $-\partial_s r$ has zero mean on each cross-section. We can find
a bounded transverse field $R_\perp$ with
\[
 \diver_\perp R_\perp=-\partial_s r,\qquad R_\perp\cdot\nu=0
       \quad\text{on the sides of the column}.
\]
For clarity, on $[0,L]^k$ a bounded function $f$ of zero mean can be
written as $\sum_{j=1}^k(f_{j-1}-f_j)$, where $f_0=f$ and $f_j$ is the
average of $f$ over the first $j$ coordinates. Take the $j$th component
to be the integral of $f_{j-1}-f_j$ from $0$ to the $j$th coordinate,
keeping the other coordinates fixed. It vanishes at both faces normal
to that coordinate, and the vector field has norm bounded by
$2\sqrt{k}L\|f\|_\infty$. Apply this on almost every section to
$f=-\partial_s r$. Thus $R=rn+R_\perp$ has zero divergence on each
column. The side faces are parallel to $n$, and the normal component
of $R_\perp$ vanishes there, so the assembled $R$ has zero divergence
in the entire cube.

Now define
\[
 Y=V+n+\beta R,\qquad
 \zeta=1+\beta\phi,\qquad u=Y/\zeta-V .
\]
For $\beta$ small, $\zeta>0$. The bound $|u|\leq1$ is equivalent to
$|n+\beta(R-\phi V)|^2\leq(1+\beta\phi)^2$. The difference between the
two sides is
\[
 \beta^2\bigl(-2\Theta+|R-\phi V|^2-\phi^2\bigr).
\]
Indeed, $n\cdot(R-\phi V)-\phi=r-\phi(1+v)=-\beta\Theta$.
Under the restriction $\beta\Theta\leq1$, $R$ has a bound independent
of $\Theta$ and $\beta$: the longitudinal component differs from
$\phi(1+v)$ by at most one, and the transverse component depends only
on $\partial_s(\phi(1+v))$. Choose $\Theta$ large enough that
$2\Theta\geq|R-\phi V|^2$ under that restriction, then choose
$\beta>0$ sufficiently small. This makes $Y=\zeta(V+u)$ an admissible
divergence-free flux.

The gain over unit speed is $Y\cdot n-\zeta=v+\beta\phi v-\beta^2\Theta$.
The middle term is positive on average because it is a variance:
\[
 \int_{S_s}\phi v
  = Q-\alpha F
  = \frac{AQ-F^2}{A+F}
  =\frac{A^2\Var_{S_s}(v)}{A+F}
  \geq\frac{A\,\Var_{S_s}(v)}{1+M},
 \qquad \Var_{S_s}(v)=\avg{(v-m)^2}{S_s}.
\]
By \eqref{eq:var}, summing over all columns and integrating along them
gives the lower bound
\begin{equation}\label{eq:gain}
 \avg{Y\cdot n-\zeta}{B}
 \geq -\delta(\rho)+\frac{\beta g}{1+M}-\beta^2\Theta .
\end{equation}

\subsection{Contradiction}
Fix the constants of the flux construction, taking
$\beta\Theta\leq g/(2(1+M))$ as well. Then the last two terms on the
right of \eqref{eq:gain} sum to at least $G=\beta g/(2(1+M))>0$.
The construction supplies a uniform bound $\|Y\|_\infty\leq K$.
Take $\varepsilon>0$ so small that $2N\varepsilon K<G/2$. Choose
a far cube as above with side $\rho$ a multiple of $L$ and so large
that $\delta(\rho)<G/2$. On this cube Lemma~\ref{lem:weak}, with
$E=\varepsilon\rho$ and $|\partial B|/|B|=2N/\rho$, gives
\[
 \avg{Y\cdot n-\zeta}{B}\leq 2N\varepsilon K<G/2 ,
\]
whereas \eqref{eq:gain} makes the same average greater than $G/2$.
This excludes pinning and completes the proof of
Theorem~\ref{thm:main}. \qed

The argument uses steadiness to make $w$ a function of position alone.
For a time-dependent current the corresponding inequality also contains
$\partial_t w$, while Lemma~\ref{lem:weak} only controls spatial boundary
terms. The compactness argument in the sufficiency proof gives a
uniform travel-time coefficient $a<1$ without an explicit formula for it.

\subsection*{Acknowledgment}
This paper builds on ideas developed with Sergei Ivanov and Alexei
Novikov. I used Claude Max and Astra 6 Pro for assistance with the
draft.

\end{document}